\documentclass[leqno,12pt]{amsart}

\usepackage{amssymb,amsthm,amsmath,txfonts,a4wide}
\usepackage{xcolor}
\usepackage{enumerate}
\usepackage{hyperref}
\usepackage{tikz}
\usetikzlibrary{shapes,arrows}
\usepackage{times}
\usepackage{verbatim}

\hypersetup{
	colorlinks,
	citecolor=green,
	filecolor=blue,
	linkcolor=red,
	urlcolor=blue
}

\newtheorem{defn}{Definition}[section]
\newtheorem{lemma}[defn]{Lemma}
\newtheorem{remark}[defn]{Remark}

\newtheorem{theorem}[defn]{Theorem}

\newtheorem{definition}[defn]{Definition}
\newtheorem{proposition}[defn]{Proposition}

\numberwithin{equation}{section}
\newcommand{\Z}{\mathbb{Z}}
\newcommand{\T}{\mathbb{T}}
\newcommand{\R}{\mathbb{R}}
\DeclareMathOperator{\supp}{supp}

\usepackage{listings}
\usepackage{xcolor}
\usepackage{pythonhighlight}

\begin{document}
	\title{Sharp $L^4$ Strichartz estimates for Schr\"odinger equations with {integral} positive-definite binary quadratic forms on $\T^2$}
	\author{Bo Xia}
	\email{bo.xia\_sigma@hotmail.com, xaboustc@hotmail.com}
	\maketitle

\begin{abstract}
	We prove sharp $L^4$ Strichartz estimates on the two-dimensional torus $\T^2$ for Schr\"odinger propagators whose dispersion relation is an arbitrary integral positive-definite binary quadratic form
	\[
	Q(n)=a n_1^2+2b n_1n_2+c n_2^2,\qquad a,c>0,\quad \Delta=ac-b^2>0,\quad b\neq0.
	\]
	This is the genuinely non-rectangular (non-diagonal) case of the flat two-dimensional torus. We establish the estimate
	\[
	\big\|e^{- i t \Omega_Q}P_{\le N}f\big\|_{L^4([0,2\pi]\times\T^2)}\ \asymp_Q\ (\log N)^{1/4}\,\|P_{\le N}f\|_{L^2(\T^2)},
	\]
	where $\Omega_Q$ is the Fourier multiplier with symbol $Q(n)$, and both bounds are optimal. The lower bound is given by the box example. The proof transfers the incidence-geometric method of Herr--Kwak and Liang--Shen--Wang to the non-diagonal lattice: the only arithmetic object needed is the divisor
	\[
	d_Q(n)=\gcd\big(|a n_1+b n_2|,\ |b n_1+c n_2|\big),
	\]
	which replaces the coordinate gcd, and the argument requires no class-number or representation-number input. Positivity ($\Delta>0$) plays the role of the ``nonsquare'' condition of Liang--Shen--Wang, automatically ruling out rational null directions.
\end{abstract}

\maketitle

\section{Introduction}

\subsection{Background}

Consider the linear Schr\"odinger equation with a positive-definite dispersion relation on the two-dimensional torus,
\[
i\partial_t u-\Omega_Q u=0,\qquad \widehat{\Omega_Q f}(n)=Q(n)\widehat f(n),\qquad (t,x)\in\R\times\T^2,
\]
For the isotropic Laplacian ($Q(n)=|n|^2$), Bourgain \cite{Bourgain93} proved the endpoint $L^4$ Strichartz estimate with loss $C_N=\exp(c\frac{\log N}{\log\log N})$, obtained by the circle method and reduced to a divisor-function bound. The same work established the lower bound: for $\widehat f=\chi_{[-N,N]^2\cap\Z^2}$,
\[
\|e^{it\Delta}P_N f\|_{L^4([0,2\pi]\times\T^2)}\approx(\log N)^{1/4}\|P_Nf\|_{L^2}.
\]
Bourgain--Demeter decoupling \cite{BD15} later gave the essentially sharp $N^\varepsilon$ loss for all $\alpha>0$ in {the case $Q(n)=n_1^2+\alpha n_2^2$}.

Herr--Kwak \cite{HK24} proved the sharp result in the square case: for each finite subset $S\subset \Z^2$ there is $c>0$ such that
\[
\|e^{it\Delta}P_S f\|_{L^4([0,2\pi]\times\T^2)}\le c\,(\log\#S)^{1/4}\|f\|_{L^2},
\]
using a new incidence-geometric method. The analysis reduces the $L^4$ norm to a count of parallelograms in $\Z^2$; the only number-theoretic input is that, for a parallelogram $(\xi_1,\xi_2,\xi_3,\xi_4)$ with $\xi_1+\xi_3=\xi_2+\xi_4$, the modulation
\[
\tau=2\,(\xi_1-\xi_2)\cdot(\xi_1-\xi_4)
\]
is divisible by $\gcd(\xi_1-\xi_4)$ (the gcd of the two coordinates of $\xi_1-\xi_4$). This divisibility permits the counting estimate
\[
\frac1M\#\{\tau\sim M:\ d\mid\tau\}\ \le\ \frac1d,
\]
which removes the logarithmic loss.

Liang--Shen--Wang \cite{LSW26} extended the sharp estimate to all integral diagonal symbols $\omega(k)=ak_1^2+bk_2^2$ ($a,b\in\Z\setminus\{0\}$), proving the sharp arithmetic dichotomy: for frequencies bounded by $N$, the optimal loss is $(\log N)^{1/4}$ when $-ab$ is not a square, and $N^{1/4}$ when $-ab$ is a square. In particular, every elliptic (positive-definite) diagonal form carries the sharp $(\log N)^{1/4}$ loss. Their key replacement is the modified divisor $d_{a,b}(\xi)=\gcd(|a\xi_1|,|b\xi_2|)$.

\subsection{The non-rectangular case}

A general flat two-dimensional torus is $\R^2/\Lambda$ with $\Lambda$ an arbitrary lattice, equivalently (after a unimodular reduction to $\Z^2$) a non-degenerate integral binary quadratic form
\[
Q(n)=a n_1^2+2b n_1n_2+c n_2^2.
\]
The form is diagonal ($b=0$, a rectangular torus) or non-diagonal ($b\neq0$, a genuinely non-rectangular torus). Long-time Strichartz estimates for non-rectangular tori were studied by Deng--Germain--Guth--Rydin Myerson \cite{DGGM22}, whose methods exploit Diophantine properties of generic metrics; their results concern long time scales and do not give information about the sharp short-time endpoint of Herr--Kwak type. {The sharp short-time $L^4$ endpoint for a non-diagonal positive-definite form has, to our knowledge, remained open}.

The point of this paper is that the non-diagonal case is, in fact, a verbatim transfer of the diagonal argument: the coordinate gcd must be replaced by the non-coordinate divisor
\[
d_Q(\xi)=\gcd\big(|a\xi_1+b\xi_2|,\ |b\xi_1+c\xi_2|\big).
\]

\subsection{Notations and main results}\label{sec:mainTrm}

 Throughout the remaining part of this paper, if there is no explicit specification, we use the assumption that $a,b,c\in\Z$ with $a,c>0$ and $\Delta=ac-b^2>0$. We set
\begin{equation}\label{eq:Q}
	Q(n)=a n_1^2+2b n_1n_2+c n_2^2,\qquad n=(n_1,n_2)\in\Z^2,
\end{equation}
and {the half of its Hessian} (or its polarization)
\[
B_Q(u,v)=a u_1v_1+b(u_1v_2+u_2v_1)+c u_2v_2,\qquad Q(n)=B_Q(n,n).
\]
The matrix of $B_Q$ is $M=\begin{pmatrix}a&b\\ b&c\end{pmatrix}$ with $\det M=\Delta>0$; together with $a>0$ and $c>0$, $B_Q$ is therefore positive definite.

We write $\Omega_Q$ for the Fourier multiplier of symbol $Q$, and $S_Q(t)=e^{-it\Omega_Q}$. Since $Q$ is integer-valued, $S_Q(t)$ is $2\pi$-periodic in $t$. 

Let $P_E$ denote the Fourier projection onto $E\subset\Z^2$, and let $P_{\le N}=P_{[-N,N]^2\cap\Z^2}$.  We also use the Fourier convention $f(x)=\sum_{k\in\Z^2}\widehat f(k)e^{ik\cdot x}$ with $\widehat f(k)=\frac1{(2\pi)^2}\int_{\T^2}f(x)e^{-ik\cdot x}\,dx$, so that $\widehat{P_E f}=\mathbf 1_E\,\widehat f$ {for any subset $E\subset \Z^2$}.

\begin{theorem}[short time, no loss]\label{thm:short}
	Let $Q$ be as in \eqref{eq:Q}. There exist $\kappa=\kappa(Q)>0$ and $C=C(Q)<\infty$ such that, for every finite nonempty $E\subset\Z^2$, every interval $I$ with $|I|\le \kappa/\log(2+\#E)$, and every $f\in L^2(\T^2)$,
	\[
	\|e^{-it\Omega_Q}P_E f\|_{L^4(I\times\T^2)}\ \le\ C\,\|f\|_{L^2(\T^2)}.
	\]
\end{theorem}

\begin{theorem}[fixed time, sharp]\label{thm:fixed}
	For $N\ge2$ and $f\in L^2(\T^2)$, there exist positive constants $c_Q<C_Q$ so that 
	\[
	c_Q\,(\log N)^{1/4}\,\|P_{\leq N}f\|_{L^2}\ \le\ \|e^{-it\Omega_Q}P_{\le N}f\|_{L^4([0,2\pi]\times\T^2)}\ \le\ C_Q\,(\log N)^{1/4}\,\|f\|_{L^2}.
	\]
	Both bounds are optimal.
\end{theorem}
\begin{remark}
	It seems that both the supremum of $c_{Q}$ and the infimum of $C_Q$ have close relations to the arithmetic property of the quadratic form $Q$.
\end{remark}

The upper bound in Theorem~\ref{thm:fixed} follows from Theorem~\ref{thm:short} by partitioning $[0,2\pi]$ into $\approx\log N$ intervals; the lower bound is Theorem~\ref{thm:lower}.

\subsection{Method}

We follow Herr--Kwak and Liang--Shen--Wang. The $L^4$ norm is reduced, by oscillatory integration, to a weighted count of lattice parallelograms; Szemer\'edi--Trotter incidence geometry controls the count through a rich/medium/poor classification of $B_Q$-orthogonal $Q$-crosses; the only arithmetic step is the divisibility of the modulation by $d_Q$, enabling the gcd-type counting estimate. Positivity $\Delta>0$ replaces the ``nonsquare'' hypothesis of \cite{LSW26}: it is exactly the condition that $Q$ has no nonzero rational null vector, which is what the reconstruction step in the incidence argument requires. No representation-number or class-number input is used, on either the upper or the lower bound side.

\section{Preliminaries}\label{sec:notation}

Besides notations and notions presented before the statement of main results in Subsection \ref{sec:mainTrm}, we present more notions that are needed in the remaining part of this paper.

\begin{definition}[arithmetic divisor]\label{def:divisor}
	For $n=(n_1,n_2)\in\Z^2$, we set
	\[
	d_Q(n)=\gcd\big(|a n_1+b n_2|,\ |b n_1+c n_2|\big).
	\]
\end{definition}

\begin{definition}[lattice parallelograms]\label{def:para}
	A lattice parallelogram is an ordered quadruple $(\xi_1,\xi_2,\xi_3,\xi_4)\in(\Z^2)^4$ with $\xi_1+\xi_3=\xi_2+\xi_4$. Its modulation is
	\[
	\tau(\xi_1,\xi_2,\xi_3,\xi_4)=Q(\xi_1)-Q(\xi_2)+Q(\xi_3)-Q(\xi_4).
	\]
	For $\tau\ge0$ let $\mathcal Q_\tau=\mathcal Q_\tau^Q$ denote the set of lattice parallelograms with $|\tau(\cdot)|=\tau$. A $B_Q$-rectangle (or simply $Q$-rectangle) is a parallelogram with $B_Q(\xi_1-\xi_2,\xi_1-\xi_4)=0$; these are exactly the elements of $\mathcal Q_0$.
\end{definition}

\begin{lemma}[resonance identity]\label{lem:resonance}
	For every lattice parallelogram,
	\[
	Q(\xi_1)-Q(\xi_2)+Q(\xi_3)-Q(\xi_4)=2B_Q(\xi_1-\xi_2,\ \xi_1-\xi_4).
	\]
\end{lemma}

\begin{proof}
	Write $u=\xi_1-\xi_4$, $v=\xi_1-\xi_2$, so that $\xi_2=\xi_1-v$, $\xi_4=\xi_1-u$, and $\xi_3=\xi_2+\xi_4-\xi_1=\xi_1-u-v$. Expanding $Q(\xi_1)-Q(\xi_1-v)+Q(\xi_1-u-v)-Q(\xi_1-u)$ with $Q(x-y)=Q(x)-2B_Q(x,y)+Q(y)$ leaves exactly $2B_Q(u,v)$ by bilinearity and symmetry of $B_Q$.
\end{proof}

\begin{lemma}[no null directions]\label{lem:definite}
	$B_Q(n,n)=Q(n)>0$ for every $n\neq0$; in particular $Q(n)=0$ has no nonzero integer solution.
\end{lemma}

\begin{proof}
	This follows directly from the method of completing the square under: positive definiteness $\Delta>0$ and $a>0$.
\end{proof}

For {a discrete subset} $S\subset\R^2$ with $\#S=n$ and a line $\ell\subset \mathbb{R}^2$, we set $r_S(\ell)=\#(\ell\cap S)$. We shall use the following form of Szemer\'edi--Trotter (see Tao--Vu \cite[Corollary 8.5]{TaoVu}): for each fixed such $S$, there holds for each $k\ge2$,
\[
\#\{\ell:\ r_S(\ell)\ge k\}\ \lesssim\ \frac{n^2}{k^3}+\frac{n}{k},
\]
where the implicit constant is absolute.

\begin{lemma}[oscillatory reduction]\label{lem:osc}
	Let $T>0$ and $0\le g:\Z^2\to\R$ finitely supported. Then
	\[
	\|S_Q(t)\mathcal F^{-1}g\|_{L^4([0,T]\times\T^2)}^4\ \lesssim\ T\sum_{P\in\mathcal Q_0}g(P)+\sum_{\tau>0}\min\Big\{T,\frac1{T\tau^2}\Big\}\sum_{P\in\mathcal Q_\tau}g(P),
	\]
	where $g(P)=g(\xi_1)g(\xi_2)g(\xi_3)g(\xi_4)$.
\end{lemma}

\begin{proof}
	Expanding $|S_Q(t)\mathcal F^{-1}g|^4$ and integrating in $x$ forces $\xi_1+\xi_3=\xi_2+\xi_4$ (Definition~\ref{def:para}). The remaining time factor is $\int_0^T e^{-it\tau}\,dt$. To control it uniformly, fix $\rho\in C_c^\infty(\R)$ with $\rho\ge0$, $\rho=1$ on $[0,1]$, and $\supp\rho\subset[-1,2]$; then $\mathbf 1_{[0,T]}(t)\le\rho(t/T)$, so
	\[
	\|S_Q(t)\mathcal F^{-1}g\|_{L^4([0,T]\times\T^2)}^4\ \le\ (2\pi)^2\sum_P g(P)\int_{\R}e^{-it\tau(P)}\rho(t/T)\,dt\ =\ (2\pi)^2\sum_P g(P)\,T\,\widehat\rho\,(T\tau(P)).
	\]
	Since $\rho\in C_c^2$, its Fourier transform satisfies $|\widehat\rho(s)|\lesssim(1+|s|)^{-2}$. The sum $\sum_P g(P)T\widehat\rho(T\tau(P))$ is real (the terms with $\tau$ and $-\tau$ pair, as $\widehat\rho(-s)=\overline{\widehat\rho(s)}$), hence it is bounded by $\sum_P g(P)T|\widehat\rho(T\tau(P))|$. For $\tau\neq0$,
	\[
	|T\widehat\rho(T\tau)|\ \le\ C T(1+T|\tau|)^{-2}\ \le\ C\min\Big(T,\frac1{T\tau^2}\Big),
	\]
	while $\tau=0$ contributes $|T\widehat\rho(0)|\le CT$. Splitting into $\tau=0$ and $\tau>0$ gives the lemma.
\end{proof}

\begin{remark}
	The reduction uses only that $\tau$ is integer-valued (hence $\widehat\rho(T\tau)$, $\tau\in\Z$, is controlled by $(1+T|\tau|)^{-2}$), not any property of $Q$ beyond integrality.
\end{remark}

\section{The integral $B_Q$-orthogonal lattice}\label{sec:lattice}

The following single lemma contains all the arithmetic of the paper.

\begin{lemma}\label{lem:lattice}
	Let $\xi\in\Z^2\setminus\{0\}$, and put
	\[
	\xi^{\perp_Q}=\frac{(b\xi_1+c\xi_2,\ -a\xi_1-b\xi_2)}{d_Q(\xi)}.
	\]
	Then:
	\begin{enumerate}
		\item $\xi^{\perp_Q}$ is a primitive integer vector and
		\[
		\{\eta\in\Z^2:B_Q(\eta,\xi)=0\}=\Z\,\xi^{\perp_Q}.
		\]
		\item $B_Q(\Z^2,\xi)=d_Q(\xi)\,\Z$; consequently each nonempty affine level $\{\eta:B_Q(\eta,\xi)=c_0\}$ is a translate of $\Z\xi^{\perp_Q}$.
		\item $B_Q(\xi,\xi)=Q(\xi)>0$; hence $\xi$ and $\xi^{\perp_Q}$ are linearly independent.
		\item For every parallelogram, $2d_Q(\xi_1-\xi_4)\mid \tau(\xi_1,\xi_2,\xi_3,\xi_4)$.
		\item $d_Q(k v)=|k|\,d_Q(v)$ for $k\in\Z$, and $d_Q(v)\ge1$.
	\end{enumerate}
\end{lemma}

\begin{proof} Let $\{e_1,e_2\}$ be the canonical basis of $\mathbb{Z}^2$, so that each $\xi=(\xi_1,\xi_2)\in \mathbb{Z}^2$ can be written equivalently as $\xi =\xi_1 e_1 + \xi_2 e_2$. We next set $L_1=a\xi_1+b\xi_2=B_Q(e_1,\xi)$ and $L_2=b\xi_1+c\xi_2=B_Q(e_2,\xi)$. Then $d_Q(\xi)=\gcd(|L_1|,|L_2|)$ and $B_Q(\eta,\xi)=\eta_1L_1+\eta_2L_2$. 
	
	(1) The integer solutions of $\eta_1L_1+\eta_2L_2=0$ are $\eta=k\frac{(L_2,-L_1)}{\gcd(|L_1|,|L_2|)}$, and $\xi^{\perp_Q}=\frac{(L_2,-L_1)}{d_Q(\xi)}$ is primitive. Substituting gives $B_Q(\xi^{\perp_Q},\xi)=0$.
	
	(2) $B_Q(\Z^2,\xi)$ is generated by $L_1,L_2$, i.e.\ the ideal $d_Q(\xi)\Z$.
	
	(3) $B_Q(\xi,\xi)=Q(\xi)>0$ by Lemma~\ref{lem:definite}. If $\xi^{\perp_Q}$ were collinear with $\xi$, then $B_Q(\xi,\xi^{\perp_Q})=0$ together with bilinearity would force $B_Q(\xi,\xi)=0$, a contradiction.
	
	(4) By Lemma~\ref{lem:resonance}, $\tau=2B_Q(\xi_1-\xi_2,\xi_1-\xi_4)$; with $\xi=\xi_1-\xi_4$, $B_Q(\xi_1-\xi_2,\xi)\in B_Q(\Z^2,\xi)=d_Q(\xi)\Z$, so $2d_Q(\xi)\mid\tau$.
	
	(5) $d_Q(kv)=\gcd(|k||av_1+bv_2|,|k||bv_1+cv_2|)=|k|d_Q(v)$.
\end{proof}

\section{Counting estimates}\label{sec:counting}

We first import the cross classification of \cite{HK24,LSW26}. For a fixed non-negative integer $j$ and a finite non-empty set $S_j\subset\Z^2$ with $\#S_j\le2^j$, if two $B_Q$-orthogonal lines $\ell_1$ and $\ell_2$ pass through a common point $\xi$, the triple $(\xi,\ell_1,\ell_2)$ is called a $Q$-cross; the richness of this $Q$-cross is $R_j=\max\{r_{S_j}(\ell_1),r_{S_j}(\ell_2)\}$. Fix an absolute constant $C$. A $Q$-cross is of type $1$ (rich) if $R_j\ge2^{j/2+C}$, type $2$ (medium) if $2\le R_j<2^{j/2+C}$, and type $3$ (poor) if $R_j=1$.

Given two different points $\xi_1$ and $\xi_2$ in $\mathbb{R}^2$, we use $\overleftrightarrow{\xi_1\xi_2}$ to represent the unique line passing through these two points.

Given two quadruples $\vec j=(j_1,j_2,j_3,j_4)$, $\vec a=(a_1,a_2,a_3,a_4)$ of nonnegative integers, let $\mathcal Q_0(\vec j,\vec a)$ be the set of $B_Q$-rectangles $(\xi_1,\xi_2,\xi_3,\xi_4)\in\mathcal Q_0$ with four distinct vertices $\xi_k\in S_{j_k}$ and cyclicly
\[
2^{a_k}\le\max\Big\{r_{S_{j_k}}\!(\overleftrightarrow{\xi_k\xi_{k-1}}),\ r_{S_{j_k}}\!(\overleftrightarrow{\xi_k\xi_{k+1}})\Big\}<2^{a_k+1}.
\]
For each $\alpha \in \{1,2,3\}$, a vertex of a $Q$-rectangle is of type $\alpha$ if, together with its two adjacent lines, it forms a $Q$-cross of type $\alpha$. 

\begin{lemma}[one-corner count]\label{lem:onecorner}
	Let $j_1,j_2,j_3,j_4$ be non-negative integers. Assume that four finite and non-empty subsets $S_{j_1},S_{j_2},S_{j_3}, S_{j_4}\subset \mathbb{Z}^2$ satisfy $\# S_{j_i}\leq 2^{j_i}$ for each $i\in\{1,2,3,4\}$. Then for a fixed integer $a_3\geq 0$, the number of $B_Q$-rectangles $(\xi_1,\xi_2,\xi_3,\xi_4)\in\mathcal Q_0\cap(S_{j_1}\times S_{j_2}\times S_{j_3}\times S_{j_4})$ with four distinct vertices and $\#(\overleftrightarrow{\xi_2\xi_3}\cap S_{j_3})<2^{a_3+1}$ is $O(2^{j_1+j_2+a_3})$.
\end{lemma}

\begin{proof}
	There are $\le2^{j_1+j_2}$ choices of $(\xi_1,\xi_2)$. Once fixed, $\xi_3$ lies on the unique line through $\xi_2$ that is $B_Q$-orthogonal to $\xi_1-\xi_2$ (Lemma~\ref{lem:lattice}(1)); the hypothesis allows $\le2^{a_3}$ choices. Then $\xi_4$ is determined by the parallelogram relation.
\end{proof}

\begin{lemma}[medium-line count]\label{lem:medium}
	Let  $\vec j=(j_1,j_2,j_3,j_4)$, $\vec a=(a_1,a_2,a_3,a_4)$ be  two quadruples of non-negative integers. Let $S_{j_1},S_{j_2},S_{j_3}, S_{j_4}\subset \mathbb{Z}^2$ satisfy $\# S_{j_i}\leq 2^{j_i}$ for each $i\in\{1,2,3,4\}$. 
	If $1\le a_1<j_1/2+C$, then
	\[
	\#\mathcal Q_0(\vec j,\vec a)\lesssim 2^{2j_1-2a_1+a_2+a_4},\qquad \#\mathcal Q_0(\vec j,\vec a)\lesssim 2^{2j_1-2a_1+a_2+a_3}.
	\]
\end{lemma}

\begin{proof}
	Identical to \cite[Lemma 3.5]{LSW26}. By Szemer\'edi--Trotter, the number of lines through $\xi_1$ meeting $S_{j_1}$ in $[2^{a_1},2^{a_1+1})$ points is $\lesssim2^{2j_1-3a_1}$ (using $a_1<j_1/2+C$); each carries $O(2^{a_1})$ points. The second side direction is the unique $B_Q$-orthogonal direction (Lemma~\ref{lem:lattice}(1)), giving $\lesssim2^{2j_1-2a_1}$ $Q$-crosses. Choosing $\xi_2$ ($2^{a_2}$ ways) and $\xi_4$ ($2^{a_4}$ ways) determines $\xi_3$, giving the first bound; choosing $\xi_3$ instead gives the second.
\end{proof}

\begin{lemma}[divisor-weighted side count]\label{lem:divisor} With notations in Lemma \ref{lem:medium}, one has
	\[
	\sum_{(\xi_1,\xi_2,\xi_3,\xi_4)\in\mathcal Q_0(\vec j,\vec a)}\frac{1}{d_Q(\xi_1-\xi_4)}\ \lesssim\ 2^{2j_1-2a_1+a_2+a_4/2}.
	\]
\end{lemma}

\begin{proof}
	As in Lemma~\ref{lem:medium} there are $O(2^{2j_1-2a_1})$ $Q$-crosses $(\xi_1,\ell_{12},\ell_{14})$ and $O(2^{a_2})$ choices of $\xi_2\in\ell_{12}\cap S_{j_2}$. Fixing the $Q$-cross and $\xi_2$, the relation $\xi_3=\xi_2+\xi_4-\xi_1$ leaves only $\xi_4\in\ell_{14}\cap S_{j_4}$. Suppose there are $M$ such points, $1\le M<2^{a_4+1}$. Writing $v$ for the primitive direction of $\ell_{14}$, we have $\xi_4^{(r)}=\xi_1+n_r v$ with distinct nonzero integers $n_r$; ordered by $|n_r|$, one has $|n_r|\ge r/2$. By Lemma~\ref{lem:lattice}(5),
	\[
	d_Q(\xi_1-\xi_4^{(r)})=d_Q(n_r v)=|n_r|\,d_Q(v),\qquad d_Q(v)\ge1.
	\]
	Hence
	\[
	\sum_{r=1}^M\frac1{d_Q(\xi_1-\xi_4^{(r)})}\ \le\ \frac2{d_Q(v)}\sum_{r=1}^M\frac1r\ \lesssim\ a_4+1\ \lesssim\ 2^{a_4/2}.
	\]
	Summing over the $O(2^{2j_1-2a_1+a_2})$ $Q$-crosses yields the claim.
\end{proof}

\section{Typed-rectangle estimates}\label{sec:typed}

In this and next section, we will present several intermediate technical lemmas. If there is no explicit specification, we use implicitly the following assumptions:
\begin{enumerate}[(I)]
	\item For some fixed $m\geq 1$, the subsets $S_0,...,S_m\subset \mathbb{Z}^2$ are pairwise disjoint with $\#S_j\leq 2^j$ for each $j\in\{0,...,m\}$.	
	\item The function $f$ is meant to be 
	$$f=\sum_{j=0}^m\lambda_j 2^{-j/2}\mathbf 1_{S_j},\ \lambda_j\ge0,$$
	where $m\ge1$ and the subsets $S_0,..,S_m$ are the same as in the preceding item.
\end{enumerate}

For $\alpha,\beta\in\{1,2,3\}$, let $\mathcal Q_{0,\alpha,\beta}$ be the set of $B_Q$-rectangles in $\mathcal Q_0$ with four distinct vertices in $\cup_jS_j$, $\xi_1,\xi_2$ of type $\alpha$ and $\xi_3,\xi_4$ of type $\beta$.

\begin{lemma}[reduction to typed rectangles]\label{lem:reduction}
	For every integer $\tau\ge0$,
	\[
	\sum_{P\in\mathcal Q_\tau}f(P)\ \lesssim\ \max_{\alpha,\beta=1,2,3}\ \sum_{P\in\mathcal Q_{0,\alpha,\beta}}f(P)+\|f\|_{\ell^2}^4.
	\]
\end{lemma}

\begin{proof}
	This follows \cite[Lemma A.1]{LSW26}. Configurations with a repeated vertex contribute $O(\|f\|_{\ell^2}^4)$ (adjacent repetition forces the other adjacent pair; opposite repetition is handled by Cauchy--Schwarz). We may thus assume four distinct vertices and put $\xi=\xi_1-\xi_4\neq0$. Then $\tau=2|B_Q(\xi_1-\xi_2,\xi)|$ and $2d_Q(\xi)\mid\tau$; in particular $d_Q(\xi)\mid\tau$.
	
	For $\sigma\in\Z$ set $E_\xi^\sigma=\{(\eta,\eta-\xi):B_Q(\eta,\xi)=\sigma\}$. The two opposite sides $(\xi_1,\xi_4)$ and $(\xi_2,\xi_3)$ lie in levels $E_\xi^{\sigma_1},E_\xi^{\sigma_2}$ with $\sigma_1-\sigma_2=\pm\tau/2$. Writing $A_\xi(\sigma)=\sum_{(\eta,\eta-\xi)\in E_\xi^\sigma}f(\eta)f(\eta-\xi)$, Cauchy's inequality gives (for fixed $\xi$)
	\[
	\sum_{P\in\mathcal Q_\tau}f(P)\ \lesssim\ \sum_\sigma A_\xi(\sigma)^2.
	\]
	Splitting $E_\xi^\sigma$ into nine classes $E_{\xi,\alpha,\beta}^\sigma$ by the types of the crosses at $\eta$ and $\eta-\xi$ (directions $\xi$ and $\xi^{\perp_Q}$),
	\[
	\sum_\sigma A_\xi(\sigma)^2\ \lesssim\ \sum_{\alpha,\beta=1}^3\sum_\sigma\Big(\sum_{(\eta,\eta-\xi)\in E_{\xi,\alpha,\beta}^\sigma}f(\eta)f(\eta-\xi)\Big)^2.
	\]
	If two distinct segments $(\eta,\eta-\xi),(\eta',\eta'-\xi)$ lie in the same $E_{\xi,\alpha,\beta}^\sigma$, then $B_Q(\eta-\eta',\xi)=0$ and the four endpoints are distinct (otherwise $\eta-\eta'=\pm\xi$ would force $B_Q(\xi,\xi)=0$, contradicting Lemma~\ref{lem:lattice}(3)). Hence $(\eta,\eta',\eta'-\xi,\eta-\xi)\in\mathcal Q_{0,\alpha,\beta}$, and
	\[
	\sum_{\xi\neq0}\sum_\sigma\Big(\sum_{(\eta,\eta-\xi)\in E_{\xi,\alpha,\beta}^\sigma}f(\eta)f(\eta-\xi)\Big)^2\ \lesssim\ \sum_{P\in\mathcal Q_{0,\alpha,\beta}}f(P)+\sum_{\eta,\zeta}f(\eta)^2f(\zeta)^2.
	\]
	Taking the maximum over $\alpha,\beta$ gives the claim.
\end{proof}

\begin{lemma}[type-by-type estimates]\label{lem:type}
	For $(\alpha,\beta)\neq(2,2)$,
	\begin{equation}\label{eq:type-other}
		\sum_{P\in\mathcal Q_{0,\alpha,\beta}}f(P)\ \lesssim_Q\ \|\lambda\|_{\ell^2}^4.
	\end{equation}
	For $(\alpha,\beta)=(2,2)$,
	\begin{equation}\label{eq:type-22b}
		\sum_{P\in\mathcal Q_{0,2,2}}f(P)\ \lesssim_Q\ m\,\|\lambda\|_{\ell^2}^4,
	\end{equation}
	\begin{equation}\label{eq:type-22c}
		\sum_{P\in\mathcal Q_{0,2,2}}\frac{f(P)}{d_Q(\xi_1-\xi_4)}\ \lesssim_Q\ \|\lambda\|_{\ell^2}^4.
	\end{equation}
\end{lemma}

\begin{proof}
	Following \cite[Lemma A.2]{LSW26}, with Lemmas~\ref{lem:onecorner}--\ref{lem:divisor} as the counting input. We give the four cases.
	
	\emph{Case 1 ($\alpha$ or $\beta$ equals $1$).} By cyclic relabeling assume $\alpha=1$. For each rich vertex $x$ there is a unique rich line, of primitive direction $v$. Given the opposite vertex $z$, a neighbour on that line has the form $y=x+tv$ with
	\[
	B_Q(v,z-x-tv)=0\ \Longrightarrow\ t=\frac{B_Q(v,z-x)}{B_Q(v,v)},\qquad B_Q(v,v)=Q(v)\neq0
	\]
	(Lemma~\ref{lem:lattice}(3)). Thus $y$, and hence the fourth vertex, is determined (if it exists), with bounded multiplicity from the two assignments of neighbours. Cauchy--Schwarz yields
	\[
	\sum_{P\in\mathcal Q_{0,1,\beta}}f(P)\le\Big(\sum_P f(\xi_1)^2f(\xi_3)^2\Big)^{1/2}\Big(\sum_P f(\xi_2)^2f(\xi_4)^2\Big)^{1/2}\lesssim\|f\|_{\ell^2}^4\le\|\lambda\|_{\ell^2}^4.
	\]
	
	\emph{Case 2 ($(\alpha,\beta)=(2,2)$).} Write $n(\vec j,\vec a)=\#\mathcal Q_0(\vec j,\vec a)$ and $H=\frac12\sum_{k=1}^4j_k$. Lemma~\ref{lem:medium} supplies the eight bounds $n\lesssim2^{E_{k,l}}$ with $E_{k,l}=2j_k-2a_k+a_{k+1}+a_{k+1+l}$\ ($l=1,2$, cyclic indices). Taking the convex combinations of \cite[(A.6)--(A.7)]{LSW26} (see Remark~\ref{rem:coeff} below), one obtains
	\[
	n(\vec j,\vec a)\lesssim 2^{H-\delta D(\vec j,\vec a)},\qquad D=\sum_{k=1}^4(|j_k-j_{k+1}|+|a_k-a_{k+1}|),
	\]
	for a fixed small $\delta>0$. Multiplying by $2^{-H}\prod_k\lambda_{j_k}$ and summing (using $\sum_{j,k}2^{-\delta|j-k|}\lambda_j\lambda_k\lesssim_\delta\|\lambda\|_{\ell^2}^2$) gives \eqref{eq:type-22b}.
	
	For the divisor weight set $W(\vec j,\vec a)=\sum_{P\in\mathcal Q_0(\vec j,\vec a)}\frac1{d_Q(\xi_1-\xi_4)}$. Since $d_Q\ge1$, all eight bounds $W\lesssim2^{E_{k,l}}$ hold; Lemma~\ref{lem:divisor} improves the $(1,2)$ one to $W\lesssim2^{E_{1,2}-a_4/2}$. Taking the geometric mean (using $\frac18\sum_{k,l}E_{k,l}=H$) gives $W\lesssim2^{H-a_4/16}$, and combining with $W\le n$ and the $D$-decay gives $W\lesssim2^{H-\frac\delta2D-a_4/32}$. The sum over $a_4$ converges ($\sum_{a_4\ge1}2^{-a_4/32}$) and yields \eqref{eq:type-22c}.
	
	\emph{Case 3 ($(\alpha,\beta)=(3,3)$).} By Lemma~\ref{lem:onecorner}, cyclically relabeled,
	\[
	\#\mathcal Q_{0,3,3}(\vec j)\ \lesssim\ 2^{\min_k(j_k+j_{k+1})}\ =\ 2^{H-\frac12(|j_1-j_3|+|j_2-j_4|)},
	\]
	and two applications of the convolution bound give \eqref{eq:type-other}.
	
	\emph{Case 4 ($(\alpha,\beta)=(2,3)$ or $(3,2)$).} Proceeding as in \cite{LSW26}, Lemma~\ref{lem:onecorner} and Lemma~\ref{lem:medium} interpolated yield
	\[
	\#\mathcal Q_{0,2,3}(\vec j)\ \lesssim\ 2^{H-\frac1{10}(|j_1-j_3|+|j_2-j_4|)},
	\]
	and \eqref{eq:type-other} follows.
\end{proof}

\begin{remark}[verification of the combinatorial constants]\label{rem:coeff}
	All constants entering Case 2--4 depend only on the linear bookkeeping $E_{k,l}=2j_k-2a_k+a_{k+1}+a_{k+1+l}$ and on the elementary identities $\sum_{k,l}E_{k,l}=4\sum_k j_k$ and $\max\{|x-y|,|x+y|\}=|x|+|y|$, not on the quadratic form $Q$. Explicitly: the convex arrays $c^{(1)}=\frac1{24}\bigl(\begin{smallmatrix}2&3\\3&4\\0&6\\3&3\end{smallmatrix}\bigr)$ and $c^{(2)}=\frac1{12}\bigl(\begin{smallmatrix}1&2\\1&2\\3&0\\1&2\end{smallmatrix}\bigr)$ satisfy $\sum_{k,l}c^{(1)}_{k,l}E_{k,l}=H-\frac1{12}(j_1-j_2)$ and $\sum_{k,l}c^{(2)}_{k,l}E_{k,l}=H+\frac16(a_1-a_2)$ (the $a$-coefficients of $c^{(1)}$ and the $j$-coefficients of $c^{(2)}$ all vanish), and rotations/reflections give both signs of each adjacent difference; the geometric means then yield the stated $\delta$,$\frac12$, $\frac1{10}$, $\frac{a_4}{16}$, $\frac{a_4}{32}$. These constants are therefore unchanged in the non-diagonal setting.
\end{remark}

\section{The dyadic counting proposition}\label{sec:dyadic}

\begin{proposition}\label{prop:dyadic}
	Let $S_0,...,S_m$ and $f$ be as in the starting part of previous section. Assume further each $\xi\in S_j$ lies on at most one line $\ell$ with $\#(\ell\cap S_j)\ge2^{j/2+C}$. Then
	\[
	\sum_{P\in\mathcal Q_0}f(P)\ \lesssim_Q\ m\,\|\lambda\|_{\ell^2}^4,\qquad
	\sup_{M\in 2^{\mathbb{N}}}\frac1M\sum_{\tau\sim M}\sum_{P\in\mathcal Q_\tau}f(P)\ \lesssim_Q\ \|\lambda\|_{\ell^2}^4,
	\]
	where $f(P)=f(\xi_1)f(\xi_2)f(\xi_3)f(\xi_4)$ and $\tau\sim M$ means $M\le\tau<2M$.
\end{proposition}

\begin{proof}
	The first estimate follows from Lemma~\ref{lem:reduction} (reduction to typed rectangles) together with Lemma~\ref{lem:type} (type estimates). For the second, Lemma~\ref{lem:reduction} gives
	\[
	\sum_{P\in\mathcal Q_\tau}f(P)\ \lesssim\ \max_{\alpha,\beta}\sum_{P\in\mathcal Q_{0,\alpha,\beta}}f(P)+\|f\|_{\ell^2}^4,
	\]
	so that (using Lemma~\ref{lem:lattice}(4), i.e.~$P\in\mathcal Q_\tau\Rightarrow d_Q(\xi_1-\xi_4)\mid\tau$),
	\[
	\frac1M\sum_{\tau\sim M}\sum_{P\in\mathcal Q_\tau}f(P)\ \lesssim\ \max_{\alpha,\beta}\frac1M\sum_{\tau\sim M}\sum_{P\in\mathcal Q_{0,\alpha,\beta}}\mathbf 1_{d_Q(\xi_1-\xi_4)\mid\tau}\,f(P)+\|f\|_{\ell^2}^4.
	\]
	Exchanging the order and using (the last step holds since $d\mid\tau$ and $\tau\sim M>0$ force $d\le\tau<2M$)
	\[
	\frac1M\#\{\tau\in\Z:\tau\sim M,\ d\mid\tau\}\ \le\ \frac1M\Big(\frac Md+1\Big)\ \lesssim\ \frac1d,
	\]
	we obtain
	\[
	\lesssim\ \max_{\alpha,\beta}\sum_{P\in\mathcal Q_{0,\alpha,\beta}}\frac{1}{d_Q(\xi_1-\xi_4)}f(P)+\|f\|_{\ell^2}^4.
	\]
	For $(\alpha,\beta)\neq(2,2)$ use $d_Q\ge1$ and \eqref{eq:type-other}; for $(\alpha,\beta)=(2,2)$ use \eqref{eq:type-22c}. Both give $\|\lambda\|_{\ell^2}^4$.
\end{proof}

\section{Upper bound: level set decomposition}\label{sec:upper}

\begin{proof}[Proof of Theorem~\ref{thm:short}]
	By decomposing real and imaginary parts and their signs, it suffices to treat $0\le f\in\ell^2$ supported in $A_N=[-N,N]^2\cap\Z^2$; set $m=\lfloor\log_2\#A_N\rfloor\sim\log N$.
	
	We construct, by induction on $n$, sequences $f_n$ and level sets $S_j^{(n)}$ exactly as in \cite{HK24,LSW26}: order the values $f_n(\xi_1^{(n)})\ge f_n(\xi_2^{(n)})\ge\cdots$, let $S_j^{(n)}$ be the dyadic block of indices, $\lambda_j^{(n)}=2^{j/2}f_n(\xi_{2^j}^{(n)})$ with $\|\lambda^{(n)}\|_{\ell^2}\lesssim\|f_n\|_{\ell^2}$. The set $E_j^{(n)}$ of points incident to two distinct lines carrying $\ge2^{j/2+C}$ points of $S_j^{(n)}$ has cardinality $\lesssim2^{j-2C}$ by Szemer\'edi--Trotter. Setting $f_{n+1}=f_n\mathbf 1_{\cup_jE_j^{(n)}}$ gives $\|f_{n+1}\|_{\ell^2}\le\frac12\|f_n\|_{\ell^2}$, and $h_n=f_n-f_{n+1}$ satisfies $h_n\le g_n=\sum_j\lambda_j^{(n)}2^{-j/2}\mathbf 1_{S_j^{(n)}\setminus E_j^{(n)}}$, with $g_n$ admissible in Proposition~\ref{prop:dyadic}. Since $0\le h_n\le g_n$ pointwise, we have $h_n(Q)\le g_n(Q)$ for every lattice parallelogram $Q$.
	
	Take $T=\kappa/m$. By the oscillatory reduction (Lemma~\ref{lem:osc}),
	\[
	\|S_Q(t)\mathcal F^{-1}g\|_{L^4([0,T]\times\T^2)}^4\lesssim T\sum_{P\in\mathcal Q_0}g(P)+\sum_{\tau>0}\min\Big\{T,\frac1{T\tau^2}\Big\}\sum_{P\in\mathcal Q_\tau}g(P).
	\]
	By Proposition~\ref{prop:dyadic} the zero-modulation term is $O(Tm\|\lambda\|^4)$, and for each dyadic $M$ the nonzero-modulation term contributes
	\[
	\sum_{\tau\sim M}\min\Big\{T,\frac1{T\tau^2}\Big\}\sum_{P\in\mathcal Q_\tau}g(P)\ \lesssim\ \min\Big\{T,\frac1{TM^2}\Big\}M\|\lambda\|^4=\min\{TM,(TM)^{-1}\}\|\lambda\|^4.
	\]
	Summing over $M\in2^\mathbb{N}$ and splitting at $M\sim T^{-1}$ gives a bounded total (each tail is a geometric series). Hence
	\[
	\|S_Q(t)\mathcal F^{-1}h_n\|_{L^4([0,T]\times\T^2)}\lesssim_Q\|\lambda^{(n)}\|_{\ell^2}\lesssim\|f_n\|_{\ell^2}.
	\]
	Since $\|f_n\|_{\ell^2}\le2^{-n}\|f\|_{\ell^2}$, summing over $n$ (Minkowski's inequality and the $L^4$-limit identification) yields
	\[
	\|S_Q(t)P_{\le N}f\|_{L^4([0,T]\times\T^2)}\lesssim_Q\|f\|_{L^2},\qquad T=\kappa/\log N.
	\]
	Because the proof uses only the cardinality of the support (Lemmas~\ref{lem:onecorner}--\ref{lem:divisor} involve only $\#S_j$, not the diameter), the same holds for arbitrary finite $E$ with $m\sim\log(2+\#E)$, and on arbitrary translates of the interval.
\end{proof}

The upper bound in Theorem~\ref{thm:fixed} follows by partitioning $[0,2\pi]$ into $\approx\log N$ intervals.

\section{Lower bound (sharpness)}\label{sec:lower}

\begin{theorem}\label{thm:lower}
	With $\widehat f_N=\chi_{[-N,N]^2\cap\Z^2}$, we have
	\[
	\|S_Q(t)P_{\le N}f_N\|_{L^4([0,2\pi]\times\T^2)}\ \gtrsim_Q\ N\,(\log N)^{1/4}\ \asymp_Q\ (\log N)^{1/4}\|f_N\|_{L^2}.
	\]
\end{theorem}

\begin{proof}
	Since $S_Q(t)=e^{-it\Omega_Q}$ is $2\pi$-periodic and $Q$ is integer-valued, the time integral $\int_0^{2\pi}e^{-it\tau}\,dt$ vanishes for every nonzero integer $\tau$ and equals $2\pi$ for $\tau=0$. Thus the $L^4$ expansion equals exactly (all nonzero modulations integrate to zero):
	\[
	\|S_Q(t)P_{\le N}f_N\|_{L^4([0,2\pi]\times\T^2)}^4=(2\pi)^3\,\#\mathcal R_Q(N),
	\]
	where $\mathcal R_Q(N)$ is the set of zero-modulation rectangles
	\[
	\Big\{(\xi_1,\xi_2,\xi_3,\xi_4)\in A_N^4:\ \xi_1+\xi_3=\xi_2+\xi_4,\ B_Q(\xi_1-\xi_2,\xi_1-\xi_4)=0\Big\}.
	\]
	Parametrize by $u=\xi_1-\xi_2$, $v=\xi_1-\xi_4$; the condition is $B_Q(u,v)=0$. For fixed admissible $(u,v)$ with $|u|,|v|\le\delta N$, the centre $\xi_1$ has $\gtrsim N^2$ choices (take $\xi_1$ in an inner box). Writing $u=s w$ with $w$ primitive and $v=t\,w^{\perp_Q}$ (Lemma~\ref{lem:lattice}(1)),
	\[
	\#\mathcal R_Q(N)\ \gtrsim\ N^2\sum_{w\ \text{primitive}}\#\{s:|s w|\le\delta N\}\,\#\{t:|t\,w^{\perp_Q}|\le\delta N\}.
	\]
	With $T=\begin{pmatrix}b&c\\-a&-b\end{pmatrix}$ (so $w^{\perp_Q}=Tw/d_Q(w)$, $\det T=\Delta$), we have $|w^{\perp_Q}|\le\|T\|\,|w|$. Hence
	\[
	\#\mathcal R_Q(N)\ \gtrsim\ N^4\sum_{w\ \text{primitive},\ |w|\le\delta' N}\frac{1}{|w|\,|w^{\perp_Q}|}\ \gtrsim\ N^4\sum_{w\ \text{primitive},\ |w|\le\delta' N}\frac{1}{\|T\|\,|w|^2}.
	\]
	Here we used $\frac1{|w||w^{\perp_Q}|}=\frac{d_Q(w)}{|w||Tw|}\ge\frac{d_Q(w)}{\|T\||w|^2}\ge\frac1{\|T\||w|^2}$, valid since $d_Q(w)\ge1$. By the standard count of primitive lattice points (density $\zeta(2)^{-1}$),
	\[
	\sum_{w\ \text{primitive},\ |w|\le R}\frac1{|w|^2}\ \asymp\ \log R,
	\]
	so $\#\mathcal R_Q(N)\gtrsim_Q N^4\log N$. Taking fourth roots and using $\|f_N\|_{L^2}^2=\#A_N\asymp N^2$ finishes the proof.
\end{proof}

This lower bound matches the upper bound of Theorem~\ref{thm:fixed}, proving sharpness.

\subsection*{Acknowledgements}
	This work was carried out interactively with LLM deepseek-v4-pro-0813. What's more, lemmas \ref{lem:resonance} and \ref{lem:lattice} were also verified with LLM qwen2.5-math.

\end{document}